\documentclass[12pt,reqno]{amsart}
\usepackage{xcolor}
\usepackage{eucal}
\usepackage{amsthm}
\usepackage{amsfonts}
\usepackage{amsmath}
\usepackage{amssymb}
\usepackage{mathrsfs}
\usepackage{epsfig}
\usepackage{float}
\usepackage{booktabs}
\usepackage{MnSymbol} 
\usepackage{hyperref}
\newcommand{\ncom}{\newcommand}

\ncom{\ul}{\underline}
\ncom{\ol}{\overline}
\ncom{\bq}{\begin{equation}}
\ncom{\eq}{\end{equation}}
\ncom{\beqn}{\begin{eqnarray*}}
\ncom{\eeqn}{\end{eqnarray*}}
\ncom{\beq}{\begin{eqnarray}}
\ncom{\eeq}{\end{eqnarray}}
\ncom{\nno}{\nonumber}
\ncom{\rar}{\rightarrow}
\ncom{\Rar}{\Rightarrow}
\ncom{\noin}{\noindent}
\ncom{\bc}{\begin{centre}}
\ncom{\ec}{\end{centre}}
\ncom{\sz}{\scriptsize}
\ncom{\rf}{\ref}
\ncom{\sgm}{\sigma}
\ncom{\Sgm}{\Sigma}
\ncom{\dt}{\delta}
\ncom{\Dt}{Delta}
\ncom{\s}{\underline{s}}
\ncom{\lmd}{\lambda}
\ncom{\Lmd}{\Lambda}
\ncom{\eps}{\epsilon}
\ncom{\pcc}{\stackrel{P}{>}}
\ncom{\dist}{{\rm\,dist}}
\ncom{\sspan}{{\rm\,span}}
\ncom{\re}{{\rm Re\,}}
\ncom{\im}{{\rm Im\,}}
\ncom{\sgn}{{\rm sgn\,}}
\ncom{\ba}{\begin{array}}
\ncom{\ea}{\end{array}}
\ncom{\eop}{\hfill{{\rule{2.5mm}{2.5mm}}}}
\ncom{\eoe}{\hfill{{\rule{1.5mm}{1.5mm}}}}
\ncom{\eof}{\hfill{{\rule{1.5mm}{1.5mm}}}}
\ncom{\hone}{\mbox{\hspace{1em}}}
\ncom{\htwo}{\mbox{\hspace{2em}}}
\ncom{\hthree}{\mbox{\hspace{3em}}}
\ncom{\hfour}{\mbox{\hspace{4em}}}
\ncom{\hsev}{\mbox{\hspace{7em}}}
\ncom{\vone}{\vskip 2ex}
\ncom{\cH}{{\mathcal H}}
\ncom{\vtwo}{\vskip 4ex}
\ncom{\vonee}{\vskip 1.5ex}
\ncom{\vthree}{\vskip 6ex}
\ncom{\vfour}{\vspace*{8ex}}
\ncom{\norm}{\|\;\;\|}
\ncom{\integ}[4]{\int_{#1}^{#2}\,{#3}\,d{#4}}
\ncom{\inp}[2]{\langle{#1},\,{#2} \rangle}
\ncom{\Inp}[2]{\Bigl\langle{#1},\,{#2} \Bigr\rangle}
\ncom{\vspan}[1]{{{\rm\,span}\#1 \}}}
\ncom{\dm}[1]{\displaystyle {#1}}
\ncom{\Hom}{\operatorname{Hom}}
\ncom{\Hol}{\operatorname{Hol}}
\ncom{\Ps}{\mathcal P_{\underline{s}}}
\ncom{\hl}{\mathcal H}

\ncom{\defin} {\overset {\text {\rm def} }{=}}

\newtheorem{theorem}{\bf Theorem}[section]
\newtheorem{example}[theorem]{\bf Example}
\newtheorem{corollary}[theorem]{\bf Corollary}
\newtheorem{lemma}[theorem]{\bf Lemma}

\newtheorem{remark}[theorem]{\bf Remark}

\newtheorem{dummy}{Theorem} 
\newenvironment{dilationtheorem}[1][]
  {%
   \begin{dummy}}
  {\end{dummy}}

\def \s{\underline{s}}

\renewcommand{\epsilon}{\varepsilon}
\renewcommand{\kappa}{\varkappa}

\begin{document}

\title[Von Neumann's inequality over the unit ball]{Spherical Dilations and von Neumann's Inequality for Multi-variable Weighted Shifts}
 \author[S. Kumar ]{Surjit Kumar}
 \address[S. Kumar]{Department of Mathematics, Indian Institute of Technology Madras, Chennai 600036, India} 
\email{surjit@iitm.ac.in}
 \author[M. K. Mal]{Milan Kumar Mal}
 \address[M. K. Mal]{Department of Mathematics, Indian Institute of Technology Madras, Chennai 600036, India}
  \email{ma21d018@smail.iitm.ac.in; milanmal1702@gmail.com}

\thanks{Support for the work of S. Kumar was provided in the form of IRG grant (Ref No. ANRF/IRG/2024/000432/MS) of Anusandhan National Research Foundation (ANRF). 
Support for the work of M. K. Mal was provided in the form of a Prime Minister's Research Fellowship (PMRF / 2502827). }


\date{}

\begin{abstract}
In this paper, we establish necessary and sufficient conditions for a multi-variable weighted shift to admit a spherical dilation. In particular, this yields a sufficient condition for a multi-variable weighted shift to satisfy von Neumann's inequality on the Euclidean unit ball. Furthermore, we show that being doubly contractive is not sufficient for a multi-variable weighted shift to satisfy von Neumann's inequality on the Euclidean unit ball, thereby answering a question posed in \cite{DGK2026} in the negative.
\end{abstract}

\renewcommand{\thefootnote}{}

\maketitle

\section{Introduction}
The classical von Neumann's inequality asserts that $$\|p(T)\| \leq \|p\|_{\infty, \overline{\mathbb D}} = \sup\{|p(z)|: z\in \overline{\mathbb D}\}$$ for every contractions $T$ on a Hilbert space and every polynomial $p\in \mathbb C[z]$, where $\mathbb D$ denotes the open unit disc in $\mathbb C$ (\cite{vN1951}). 
This inequality illustrates a significant connection between operator theory and complex analysis.
A proof of this inequality follows from Sz.-Nagy's dilation theorem, which asserts that every contraction on a Hilbert space admits a unitary dilation (see \cite[Theorem 4.2, Chapter I]{NF2010}). 
The extension of Sz.-Nagy's dilation theorem to a pair of commuting contractions was established by And\^o \cite{Ad1963}. Consequently, von Neumann's inequality persists over the bidisc: for every pair of commuting contractions $(T_1, T_2)$ and every polynomial $p \in \mathbb C[z_1, z_2]$, $$\|p(T_1, T_2)\| \leq \|p\|_{\infty, \overline{\mathbb D}^2}.$$ However, the situation changes substantially in higher dimensions.
Parrott \cite{Ps1970} constructed a triple of commuting contractions satisfying von Neumann's inequality over $\mathbb D^3$ but admitting no commuting unitary dilation. Subsequently, Kaijser and Varopoulos \cite{V1974}, as well as Crabb and Davie \cite{CD1975}, exhibited triples of commuting contractions for which von Neumann's inequality fails over $\mathbb D^3$. 
The failure of the inequality for arbitrary commuting tuples of contractions naturally prompts the study of distinguished classes of operator tuples for which the inequality remains valid. In this direction, Shields \cite{SA1974} asked whether every commuting multi-variable weighted shift with contractive coordinates satisfies von Neumann's inequality over $\mathbb D^d$. Hartz \cite{HM2017} answered this question in the affirmative, showing that every such weighted shift in fact admits a dilation to a tuple of commuting unitaries.

The unit polydisc $\mathbb D^d$ and the Euclidean unit ball $\mathbb B_d$ constitute two natural higher-dimensional analogs of the unit disc. For the ball, Drury \cite{Dr1978} established the following remarkable generalization of von Neumann's inequality: if $\boldsymbol T=(T_1, \ldots, T_d)$ is a commuting tuple satisfying $\sum_{j=1}^d T_j T_j^* \leq I$ (row contraction), then $$\|p(\boldsymbol T)\| \leq \|P(\boldsymbol S)\|$$ for every complex $d$-variable polynomial $p,$ where $\boldsymbol S$ denotes the tuple of coordinate multiplication operators on the Drury-Arveson space (see also \cite{HRS2022}). Since $\|p(\boldsymbol S)\|$ may strictly exceed $\|p\|_{\infty, \overline{\mathbb B_d}}$ when $d \geq 2$, Drury's inequality is genuinely weaker than a von Neumann inequality over the ball. In the present paper, we are concerned with the latter, stronger property: a commuting $d$-tuple $\boldsymbol T = (T_1, \ldots, T_d)$ of bounded linear operators on a Hilbert space $\mathcal H$ is said to satisfy {\it von Neumann's inequality over $\mathbb B_d$} if 
$$\|P(\boldsymbol T)\| \leq \|p\|_{\infty, \overline{\mathbb B_d}}=\sup \{|p(z)|: z\in \overline{\mathbb B_d}\}, \qquad p \in \mathbb C[z_1, \ldots, z_d].$$ 
A prototype example is the tuple of coordinate multiplication operators on the Hardy space $H^2(\mathbb B_d)$ of the unit ball.
The dilation result of M\"uller and Vasilescu \cite{MV1993} (see also \cite{At1992}) ensures that every commuting $d$-tuple which is a (joint) $d$-hypercontraction admits a dilation to a spherical isometry. This result combined with \cite{At1993} yields von Neumann's inequality over $\mathbb B_d$ for $d$-hypercontractions. 

We now introduce some terminology used throughout the paper. Let $\mathcal H$ be a complex separable Hilbert space. A $d$-tuple $\boldsymbol T=(T_1, \ldots, T_d)$ of bounded linear operators $T_1,\ldots,T_d$ on $\mathcal{H}$ is said to be commuting if $T_i T_j=T_j T_i$ for all $1\leq i, j\leq d.$ 
A commuting $d$-tuple $\boldsymbol T$ is called a {\it spherical contraction} if $\sum_{j=1}^d T_j^* T_j\leq I$, a {\it row contraction} if $\sum_{j=1}^d T_j T_j^*\leq I$, and {\it doubly contraction} if it is simultaneously a spherical contraction and a row contraction.
We say that a commuting $d$-tuple $\boldsymbol T$ is a {\it spherical isometry} if $\sum_{j=1}^d T_j^* T_j=I$, and a {\it spherical unitary} if, in addition, each $T_j$ is normal.
We say that a commuting $d$-tuple $\boldsymbol T$ on $\mathcal H$ admits a {\it spherical dilation} if there is a Hilbert space $\mathcal{K}$ containing $\mathcal{H}$ and a spherical unitary $\boldsymbol U$ on $\mathcal{K}$ such that $$\boldsymbol T^\alpha=P_{\mathcal{H}} \boldsymbol U^\alpha|_{\mathcal H} \qquad \text{ for all } \alpha=(\alpha_1, \ldots, \alpha_d)\in \mathbb Z_+^d,$$ where $P_{\mathcal{H}}$ denotes the orthogonal projection of $\mathcal{K}$ onto $\mathcal{H}$ and $\boldsymbol T^\alpha=T_1^{\alpha_1}\cdots T_d^{\alpha_d}.$ The symbol $\mathbb Z_+^d$ stands for the $d$-fold Cartesian product of $\mathbb Z_+$, the set of non-negative integers. Note that if $\boldsymbol T$ admits a spherical dilation to $\boldsymbol U$ then the Taylor joint spectrum $\sigma(\boldsymbol U)$ of $\boldsymbol U$ is contained in the unit sphere $\partial\mathbb B_d$, and the continuous functional calculus of $U$ yields von Neumann's inequality for $\boldsymbol T$ over $\mathbb B_d.$

In light of Hartz's affirmative resolution of Shields' question in \cite{HM2017}, it is natural to seek a classification of those multi-variable weighted shifts that satisfy von Neumann's inequality over $\mathbb B_d$ and, more generally, a characterization of those multi-variable weighted shifts that admit a spherical dilation. These problems were studied in \cite{DGK2026}, where the authors obtained sufficient conditions for a $d$-variable weighted shift to admit a spherical dilation; see, for instance, \cite[Theorem 5, Theorem 7]{DGK2026}.
They also exhibited examples showing that neither spherical contractivity nor row contractivity alone guarantees von Neumann's inequality over $\mathbb B_d$ for such shifts; in particular, neither condition by itself ensures the existence of a spherical dilation. Since doubly contractivity is necessary for a spherical dilation, they were led to ask \cite[Question~1]{DGK2026} whether every doubly contractive $d$-variable weighted shift satisfies von Neumann's inequality over $\mathbb B_d$.
In this paper, we answer \cite[Question~1]{DGK2026} in the negative and, more significantly, obtain a complete characterization of those $d$-variable weighted shifts that admit a spherical dilation.

We now recall some basic facts about multi-variable weighted shifts, referring the reader to \cite{JL1979} for further details. For $1 \le j \le d$, let $\epsilon_j \in \mathbb Z_+^d$ denote the $d$-tuple whose $j$th entry is $1$ and remaining entries are $0$.
Given a multi-sequence $\{w_\alpha^{(j)} : 1 \le j \le d,\ \alpha \in \mathbb Z_+^d\}$ of complex numbers, the {\it $d$-variable weighted shift} $\boldsymbol T = (T_1, \ldots, T_d)$ with respect to an orthonormal basis $\{e_\alpha : \alpha \in \mathbb Z_+^d\}$ of a Hilbert space $\mathcal H$ is defined as  $$T_j e_\alpha =w_\alpha^{(j)}e_{\alpha +\epsilon_j}, \qquad 1 \leq j \leq d, \; \alpha \in \mathbb Z_+^d.$$ By \cite[Corollary 9]{JL1979}, the operators $T_1, \ldots, T_d$ are bounded if and only if $\sup\{w_\alpha^{(j)}: 1\leq j\leq d, \alpha \in \mathbb Z_+^d\}< \infty.$ Moreover, $\boldsymbol T$ is commuting, that is, $T_j T_k =T_kT_j$ for all $1 \leq j, k\leq d$ if and only if 
\beqn w_\alpha^{(j)}w_{\alpha+\epsilon_j}^{(k)}=w_\alpha^{(k)} w_{\alpha+\epsilon_k}^{(j)}, \qquad 1\leq j,k\leq d, \;\alpha\in \mathbb Z_+^d.\eeqn
Throughout this paper, we consider only bounded, commuting $d$-variable weighted shifts $\boldsymbol T$ whose weight sequences $\{w_\alpha^{(j)}:1\leq j\leq d,\ \alpha\in\mathbb Z_+^d\}$ consist entirely of nonzero complex numbers. For brevity, such a tuple will be referred to simply as a $d$-variable weighted shift $\boldsymbol T$ with weight sequence $\{w_\alpha^{(j)}\}$.
It follows from \cite[Corollary 2]{JL1979} that $\boldsymbol T$ is unitarily equivalent to the $d$-variable weighted shift with the weight sequence $\{|w_\alpha^{(j)}|\}.$ Thus, if necessary, the weights may be assumed to be strictly positive.
 
For a $d$-variable weighted shift $\boldsymbol T$ with weight sequence $\{w_\alpha^{(j)}\}$, the multi-sequence $\beta:=\{\beta_\alpha\}_{\alpha\in \mathbb Z_+^d}$ of positive numbers defined by $\beta_\alpha=\|\boldsymbol T^\alpha e_0\|$ is referred to as the {\it moment} of $\boldsymbol T.$ The weights and the moment are related by \beqn |w_\alpha^{(j)}|=\frac{\beta_{\alpha+\epsilon_j}}{\beta_\alpha}, \qquad \alpha \in \mathbb Z_+^d, \; 1\leq j \leq d.\eeqn
On the other hand, for a given multi-sequence $\{\beta_\alpha\}_{\alpha\in \mathbb Z_+^d}$ of positive real numbers with $\beta_0=1$  and $\sup\{ \beta_{\alpha+\epsilon_j}/\beta_\alpha : \alpha \in \mathbb Z_+^d, \; 1\leq j \leq d\} < \infty$, define a $d$-variable weighted shift with weights $w_\alpha^{(j)} := \beta_{\alpha+\epsilon_j}/\beta_\alpha$ (see \cite[Proposition~8]{JL1979}).

The paper is organized as follows. In Section \ref{S2}, we construct an example of a doubly contractive $3$-variable weighted shift $\boldsymbol T$ that fails to satisfy von Neumann's inequality over $\mathbb B_3.$ This is demonstrated by exhibiting a suitable homogeneous polynomial of degree three. The example contrasts with \cite[Proposition 3]{DGK2026}, which states that every doubly contractive $d$-tuple $\boldsymbol T$ satisfies $\|p(\boldsymbol T)\|\leq \|p\|_{\infty, \overline{\mathbb B_d}}$ for any homogeneous polynomial $p$ of degree $2.$ Further, we also discuss an example of a doubly contractive $2$-variable weighted shift that fails to satisfy von Neumann's inequality over $\mathbb B_2$. 
This settles \cite[Question 1]{DGK2026} in the negative.
Section \ref{S3} is devoted to establishing the main result of this paper, namely, Theorem \ref{iff condition}, stated below. We use the term Reinhardt measure to refer to a Borel probability measure $\mu$ supported on $\partial\mathbb B_d$ and invariant under the natural action of the $d$-torus $\mathbb T^d$.
\begin{dilationtheorem} \label{iff condition}
    A $d$-variable weighted shift $\boldsymbol T$ with weight sequence $\{w_\alpha^{(j)}\}$ admits a spherical dilation if and only if there exists a family $(\mu_{\alpha, \gamma})_{\alpha, \gamma \in \mathbb Z_+^d}$ of complex regular Borel measures on $\partial\mathbb B_d$ satisfying the following conditions:
    \begin{enumerate}
        \item [(R)] For every $\alpha, \gamma \in \mathbb Z_+^d,$ Borel subset $\Delta \subseteq \partial\mathbb B_d$, and $e^{i\varphi} \in \mathbb T^d$,  $$\mu_{\alpha, \gamma}(e^{i\varphi} \Delta)=e^{i \varphi \cdot (\alpha-\gamma)} \mu_{\alpha, \gamma}(\Delta),\; \text{ and }\;  \mu_{\alpha}(\Delta):= \mu_{\alpha, \alpha}(\Delta) \text{ is a Reinhardt measure}.$$
        
        \item  [(M)] $\int_{\partial\mathbb B_d} z^\alpha d\mu_{\gamma, \gamma+\alpha}(z)=\frac{\beta_{\gamma+\alpha}}{\beta_\gamma}$ for all $\alpha, \gamma \in \mathbb Z_+^d.$
        \item [(P)] For every finitely supported family $(h_\alpha)_{\alpha \in \mathbb Z_+^d}$ of complex numbers and every Borel subset $\Delta\subseteq \partial\mathbb B_d$
        $$ \sum_{\alpha, \gamma} h_\alpha \overline{h_\gamma} \mu_{\alpha, \gamma}(\Delta) \geq 0.$$
    \end{enumerate}
\end{dilationtheorem}

The motivation for considering a family of complex regular Borel measures satisfying conditions $(R)$, $(M)$, and $(P)$ comes from the scalar spectral measure associated with a spherical isometry. Indeed,  if a $d$-variable weighted shift $\boldsymbol T$ with weight sequence $\{w_\alpha^{(j)}\}$ is a spherical isometry, then, by \cite[Observation 1.4]{CY1995}, there exists a Reinhardt measure $\mu$ such that $\beta_\alpha^2=\|z^\alpha\|^2_{L^2(\partial \mathbb B_d,\mu)}$ for all $\alpha\in \mathbb Z_+^d$ (see also \cite[Remark 2.2]{CK2014}).
 For suitable constants $c_{\alpha, \gamma}\in \mathbb C$, the family $(\mu_{\alpha, \gamma})_{\alpha, \gamma\in \mathbb Z_+^d}$ of complex Borel measures given by  $d\mu_{\alpha, \gamma}(z)= c_{\alpha, \gamma}z^\alpha \bar{z}^\gamma d\mu(z)$ satisfies conditions $(R), \; (M)$, and $(P).$ 
 The proof of the sufficiency of these conditions follows the approach underlying the proof of Stinespring's dilation theorem (see \cite[Theorem 4.1]{VP2002}). As application of Theorem \ref{iff condition}, we recover \cite[Theorem 5]{DGK2026} and \cite[Theorem 7]{DGK2026}.

\section{Failure of von Neumann's inequality}\label{S2}
In \cite[Question 1]{DGK2026}, the authors ask whether every doubly contractive $d$-variable weighted shift satisfies von Neumann's inequality over $\mathbb B_d.$ In the same paper, they establish that the inequality
$\|p(\boldsymbol T)\|\leq \|p\|_{\infty, \overline{\mathbb B_d}}$
holds for every homogeneous polynomial $p$ of degree $2$ whenever $\boldsymbol T$ is a doubly contractive $d$-tuple (see \cite[Proposition 3]{DGK2026}). 

In this section, we construct a doubly contractive $3$-variable weighted shift $\boldsymbol T$ and a homogeneous polynomial $p$ of degree $3$ for which the inequality $\|p(\boldsymbol T)\|\leq \|p\|_{\infty, \overline{\mathbb B_d}}$ fails. This contrasts with \cite[Proposition 3]{DGK2026} and settles \cite[Question 1]{DGK2026} in the negative. Furthermore, we also provide an example of a doubly contractive $2$-variable weighted shift that fails to satisfy von Neumann's inequality over $\mathbb B_2.$

\begin{example}
    Let $\epsilon, \tau >0$ be two positive real numbers and set $b=\frac{1}{6}-\epsilon.$ Consider a multi-sequence $\{\beta_\alpha\}_{\alpha\in \mathbb Z_+^3}$ given as follows:
   \beqn
\beta_\alpha^2=
\begin{cases}
1,
    &\alpha=(0,0,0),\\[1mm]
\frac{1}{3},
    &\alpha=(1,0,0), (0,1,0), (0,0,1),\\[1mm]
\epsilon,
    &\alpha=(2,0,0),(0,2,0),(0,0,2),\\[1mm]
b,
    &\alpha=(1,1,0), (1,0,1), (0,1,1),\\[1mm]
\tau,
    &\alpha=(1,1,1),\\[1mm]
\epsilon^2,
    &|\alpha|=3,\ \alpha\neq(1,1,1),\\[1mm]
\epsilon^{|\alpha|-1},
    &|\alpha|\geq4.
\end{cases}
\eeqn
Let $\boldsymbol T=(T_1,T_2, T_3)$ be a $3$-variable weighted shift with the weight sequence $\{w_\alpha^{(j)}\}$ associated with moment $\{\beta_{\alpha}\}_{\alpha\in \mathbb Z_+^3},$ that is, $w_\alpha^{(j)}=\frac{\beta_{\alpha+\epsilon_j}}{\beta_\alpha}$ for all $\alpha\in \mathbb Z_+^3$ and $j=1,2,3.$ 
 For every $\alpha \in \mathbb Z_+^3$, set 
$$C_\alpha=\sum_{j=1}^3 \frac{\beta_{\alpha+\epsilon_j}^2}{\beta_\alpha^2}, \text{ and } R_\alpha=\sum_{j: \alpha_j >0} \frac{\beta_\alpha^2}{\beta^2_{\alpha-\epsilon_j}}.$$
 Then $$\left(\sum_{j=1}^3 T_j ^* T_j\right) e_\alpha =C_\alpha e_\alpha, \quad \left(\sum_{j=1}^3 T_j T_j^*\right)e_\alpha=R_\alpha e_\alpha.$$
For ease of calculation, the table below lists the values of $C_\alpha$ and $R_\alpha$, up to permutations of the coordinates. The table uses the notation $s(\alpha)$ for $\#\{j\in\{1,2,3\}:\alpha_j>0\} \leq 3.$ 

\begin{center}
\renewcommand{\arraystretch}{1.5}
\setlength{\tabcolsep}{12pt}
\begin{tabular}{|c|c|c|}
\hline
$\alpha$ & $C_\alpha$ & $R_\alpha$\\
\hline
$(0,0,0)$ & $1$ & $0$\\
\hline
$(1,0,0)$ & $1-3\epsilon$ & $1/3$\\
\hline
$(2,0,0)$ & $3\epsilon$ & $3\epsilon$\\
\hline
$(1,1,0)$ & $(\tau+2\epsilon^2)/b$ & $6b$\\
\hline
$(3,0,0)$ & $3\epsilon$ & $\epsilon$\\
\hline
$(2,1,0)$ & $3\epsilon$ & $\epsilon+\epsilon^2/b$\\
\hline
$(1,1,1)$ & $3\epsilon^3/\tau$ & $3\tau/b$\\
\hline
$(4,0,0)$ & $3\epsilon$ & $\epsilon$\\
\hline
$(3,1,0),\ (2,2,0)$ & $3\epsilon$ & $2\epsilon$\\
\hline
$(2,1,1)$ & $3\epsilon$ & $2\epsilon+\epsilon^3/\tau$\\
\hline
$|\alpha|\geq5$ & $3\epsilon$ & $s(\alpha)\epsilon$\\
\hline
\end{tabular}
\end{center}
 Fix $0< \epsilon <\frac{1}{18}$ and $\frac{1}{27}< \tau \leq \frac{1}{18}-\frac{\epsilon}{3}.$ With this choice of $\epsilon$ and $\tau$, we have $$\frac{1}{9}< b < \frac{1}{6},\qquad\tau\leq\frac {b}{3},\qquad 3\epsilon^2<\frac{1}{108}<b,\qquad 3\epsilon^3<\frac{1}{1944}<\frac{1}{27}<\tau.$$
 It follows that $$1-3\epsilon <1, \qquad 3\epsilon<1, \qquad\frac{\tau+2\epsilon^2}{b} \leq\frac{1}{3}+\frac{2\epsilon^2}{b}<1, \qquad \frac{3\epsilon^3} {\tau}<1.$$
 Consequently, $C_\alpha \leq 1$ for all $\alpha\in \mathbb Z_+^3$. Similarly, since
 $$6b <1, \qquad \epsilon+\frac{\epsilon^2}{b}  <\frac{1}{18}+\frac{1}{36}  =\frac{1}{12}<1,\qquad \frac{3\tau}{b}\leq1, \qquad 2\epsilon+\frac{\epsilon^3}{\tau} <\frac{1}{9}+\frac{1}{3} =\frac{4}{9}<1,$$
 $R_\alpha \leq 1$ for all $\alpha \in \mathbb Z_+^3.$ Hence, $\boldsymbol T$ is a doubly contractive $3$-variable weighted shift.

Let $p(z)=z_1z_2z_3$. Then for any $z\in \mathbb B_3$, the arithmetic-geometric mean inequality gives
$$ |p(z)|^2 =|z_1|^2|z_2|^2|z_3|^2 \leq \left(\frac{|z_1|^2+|z_2|^2+|z_3|^2}{3}\right)^3 \leq\frac1{27}\,$$
and the equality holds at $z=(1/\sqrt3,1/\sqrt3,1/\sqrt3)$, that is, $\|p\|_{ \infty, \overline{\mathbb B_3}}=\frac{1}{\sqrt{27}}$.
On the other hand, 
$$T_1T_2T_3e_0 =\frac{\beta_{(1,1,1)}}{\beta_0}e_{(1,1,1)} =\sqrt{\tau}\,e_{(1,1,1)}.$$
Therefore,
$$ \|p(\boldsymbol T)\|^2 \geq\|p(\boldsymbol T)e_0\|^2=\tau>\frac1{27}.$$
Thus $\boldsymbol T$ fails to satisfy von Neumann's inequality over $\mathbb B_3.$
\end{example}

In the following example, we construct a doubly contractive $2$-variable weighted shift that fails to satisfy von Neumann's inequality over $\mathbb B_2$.

\begin{example}
    Let $\epsilon, \alpha >0$ be two positive real numbers, and let $$(c_0, c_1, \ldots, c_8)=(\alpha^4, \alpha^3, \alpha^2, \alpha, 1+\epsilon, \alpha, \alpha^2, \alpha^3, \alpha^4).$$ For any $a, b \in \mathbb Z_+$, define $$C_{a,b}=\begin{cases}
        \sum_{r=0}^ {8-a-b} \binom{8-a-b}{r} c_{a+r} & \text{ if } a+b \leq 8\\
        2^{8-a-b} & \text{ if } a+b >8.
    \end{cases}$$
Then $C_0:=C_{0,0}=2\alpha^4+16\alpha^3+56 \alpha^2+112 \alpha +70(1+\epsilon).$
Consider a 2-variable sequence $\{\beta_{(a,b)}\}_{(a,b) \in \mathbb Z_+^2}$ given by $\beta_{(a,b)}=\sqrt{\frac{C_{a,b}}{C_0}}.$ Let $\boldsymbol T=(T_1, T_2)$ be a $2$-variable weighted shift with weight sequence $\{w_{(a,b)}^{(j)}\}$ associated with the moment $\{\beta_{(a,b)}\}_{(a,b) \in \mathbb Z_+^2}.$ 

{\noindent $\mathrm{ Step-I\; (spherical\;contraction):}$} Let $(a,b) \in \mathbb Z_+^2$ such that $a+b < 8.$ Then 
\beqn C_{a+1, b}=\sum_{r=0}^{8-(a+1+b)} \binom{8-(a+1+b)}{r} c_{a+1+r}=\sum_{s=0}^m \binom{m-1}{s-1}  c_{a+s},\\
C_{a, b+1}=\sum_{r=0}^{8-(a+b+1)}\binom{8-(a+b+1)}{r} c_{a+r}= \sum_{r=0}^m \binom{m-1}{r} c_{a+r}, \eeqn
where $m=8-a-b.$
Hence, \beq \label{eq 5} C_{a+1,b}+C_{a, b+1}=\sum_{r=0}^{m} \left (\binom{m-1}{r-1}+ \binom{m-1}{r}\right)c_{a+r}=\sum_{r=0}^m \binom{m}{r} c_{a+r}=C_{a,b}.\eeq 
Then for every $(a,b) \in \mathbb Z_+^2$ with $a+b < 8,$ we have \beqn |w_{(a,b)}^{(1)}|^2 +|w_{(a,b)}^{(2)}|^2=\frac{C_{a+1,b}}{C_{a,b}}+\frac{C_{a, b+1}}{C_{a,b}}=1.\eeqn
If $a+b=8$, then $C_{a,b}=c_a$ and $C_{a+1, b}=C_{a, b+1}= \frac{1}{2}. $ Further, if $\alpha \geq 1$, then $\frac{C_{a+1,b}}{C_{a,b}}+\frac{C_{a, b+1}}{C_{a,b}}\leq 1.$ 
For $a+b \geq 9$, we get $\frac{C_{a+1, b}}{C_{a,b}}=\frac{C_{a, b+1}}{C_{a,b}}=\frac{1}{2}.$ Consequently, $\boldsymbol T$ is a spherical contraction.

{\noindent $\mathrm{ Step-II\; (row\;contraction):}$} Note that a sequence $\{x_k\}$ of positive real numbers is log convex if $x_k ^2 \leq x_{k-1} x_{k+1}.$ It is easy to verify that if a sequence $\{x_k\}$ is log convex then the sequence $\{y_k\}$ given by $y_k=x_k+x_{k+1}$ is also a log convex sequence. If  $1+\epsilon \leq \alpha$ then the sequence $(C_{0,8}, C_{1, 7}, \ldots, C_{8,0})$ is log convex. By above property, $(C_{0,7}, C_{1, 6}, \ldots, C_{7,0})$ is also log convex. Applying this repeatedly, we get $(C_{0,n}, C_{1, n-1}, \ldots, C_{n,0})$ is log convex for all $n\leq 8.$

For all $(a,b)\in \mathbb Z_+^2$ with $a+b=n\leq 8$, it follows from \eqref{eq 5} that $C_{a-1,b}=C_{a, n-a}+C_{a-1, n-(a-1)}=x_a+ x_{a-1}$, where $x_a=C_{a, n-a}.$ 
Since $(x_a)_{a=0}^n$ is log convex for $n \leq 8$,
\beqn \frac{C_{a,b}}{C_{a-1,b}}+\frac{C_{a,b}}{C_{a, b-1}}=\frac{x_a^2 +x_a x_{a+1}+x_a^2+x_{a-1}x_a}{(x_a+x_{a-1})(x_a+x_{a+1})}\leq 1,\eeqn
for all $(a,b)\in \mathbb Z_+^2$ with $a+b \leq 8.$
If $a+b=9$, then $C_{a,b}=\frac{1}{2}$, $C_{a-1,b}=c_{a-1}$ and $C_{a, b-1}=c_a$. Since $c_a \geq 1$ for all $a=0,1,\ldots,8$, $$\frac{C_{a,b}}{C_{a-1,b}}+\frac{C_{a,b}}{C_{a, b-1}}= \frac{1}{2}\left(\frac{1}{c_{a-1}}+\frac{1}{c_{a}}\right) \leq 1.$$ 
If $a+b \geq 10$ then $\frac{C_{a,b}}{C_{a-1,b}}+\frac{C_{a,b}}{C_{a,b-1}}=1$. This shows that $\boldsymbol T$ is a row contraction. 

Thus, $\boldsymbol T$ is doubly contractive whenever $\alpha \geq 1+\epsilon.$

{\noindent $\mathrm{ Step-III\; (failure\;of \; von \; Neumann's \; inequality):}$} Let $p(z_1, z_2)=\frac{9}{2}(z_1^7z_2+z_1z_2^7)$. For any $z=(z_1,z_2)\in \partial\mathbb B_2$, set $t=|z_1|^2$ and $ u=t(1-t)$. Then $|z_2|^2=1-t$, $|z_1z_2|^2=u$ and $$|p(z)|^2\leq \frac{81}{4}|z_1z_2|^2 (|z_1|^6+|z_2|^6)^2=\frac{81}{4}t(1-t)(t^3+(1-t)^3)^2=\frac{81}{4} u(1-3u)^2.$$
Since $f(u)= u(1-3u)^2$ attains its maximum at $u=\frac{1}{9}$ and $f(\frac{1}{9})=\frac{4}{81}$, $|p(z)|^2 \leq 1.$
Moreover, $|p(z_0)|^2=1$ for $z_0=(\sqrt{\frac{3+\sqrt{5}}{6}}, \sqrt{\frac{3-\sqrt{5}}{6}}).$ Hence, $\|p\|_{ \infty, \overline{\mathbb B_2}}=1.$ 

If we choose $\frac{27}{4} \leq \alpha \leq 7$ and $0 \leq \epsilon < \frac{1}{20}$ then $\boldsymbol T$ is doubly contractive and $$\|p(\boldsymbol T)e_0\|^2 =\frac{81}{4} \frac{2\alpha^3}{C_0}>1.$$ 
We therefore obtain a doubly contractive $2$-variable weighted shift that fails to satisfy von Neumann's inequality over $\mathbb B_2.$ 
\end{example}

\section{A characterization for spherical dilation} \label{S3}
In \cite{DGK2026}, Theorem 5 and Theorem 7 provide sufficient conditions that ensure a spherical dilation of a $d$-variable weighted shift.
In this section, we establish necessary and sufficient conditions for the existence of a spherical dilation of a $d$-variable weighted shift $\boldsymbol{T}$. As an application, we recover the aforementioned results of \cite{DGK2026}. We begin with the following lemma.

\begin{lemma} \label{lemma invariance}
    Let $\boldsymbol{T}$ be a $d$-variable weighted shift on $\mathcal{H}$ that admits a spherical dilation $\boldsymbol{S}=(S_1, \ldots, S_d)$ on $\mathcal{K} \supseteq \mathcal{H}.$ Then $\boldsymbol T$ admits a spherical dilation $\tilde {\boldsymbol{S}}=(\tilde S_1, \ldots, \tilde S_d)$ on $\tilde {\mathcal{K}}=L^2(\mathbb{T}^d, \mathcal{K})$ together with a unitary representation $\pi$ of $\mathbb T^d$ satisfying:
    \begin{enumerate}
        \item [(i)] $\pi(e^{i\varphi}) \tilde{S}_j = e^{-i\varphi_j} \tilde S_j\pi(e^{i\varphi})$ for all $j=1,\ldots, d$ and $e^{i\varphi}=(e^{i \varphi_1}, \ldots, e^{i \varphi_d}) \in \mathbb T^d;$
        \item [(ii)] $\pi(e^{i\varphi})E(\Delta)=E(e^{i\varphi} \Delta) \pi(e^{i\varphi})$ for all Borel subset $\Delta \subseteq \partial \mathbb B_d$ and $e^{i\varphi}\in \mathbb T^d,$ where $E$ is the spectral measure of $\tilde{\boldsymbol S}$ and $(e^{i \varphi_1}, \ldots, e^{i \varphi_d}) (z_1,\ldots, z_d)=(e^{i\varphi_1}z_1, \ldots, e^{i\varphi_d}z_d).$
    \end{enumerate}
    
\end{lemma}
\begin{proof}
Consider the space $\tilde {\mathcal{K}}=L^2(\mathbb T^d, \mathcal{K}),$ that is, the space of all measurable functions $f : \mathbb T^d \to \mathcal K$ with respect to the normalized Haar measure $\frac{d\theta}{(2\pi)^d}$ on $\mathbb T^d$ such that 
$$\int_{\mathbb T^d} \|f(e^{i\theta})\|_{\mathcal{K}}^2 \frac{d\theta}{(2\pi)^d} <\infty.$$
    Let $\{e_\alpha\}_{\alpha \in \mathbb Z_+^d}$ be an orthonormal basis of $\mathcal{H}.$ We define $W: \mathcal{H} \to \tilde {\mathcal K},$ by $(We_\alpha)(e^{i\theta}):=e^{i \theta\cdot \alpha}e_\alpha$ for all $\alpha=(\alpha_1, \ldots, \alpha_d)\in \mathbb Z_+^d$, where $e^{i\theta}=(e^{i\theta_1},\ldots, e^{i\theta_d})\in \mathbb T^d$, and $\theta \cdot \alpha=\alpha_1\theta_1+\cdots+ \alpha_d \theta_d $. Note that $\{We_\alpha\}_{\alpha \in \mathbb Z_+^d}$ is an orthonormal subset of $\tilde {\mathcal{K}}$ and $W$ embeds $\mathcal{H}$ into $\tilde {\mathcal{K}}$ isometrically. For every $1\leq j \leq d$, define $\tilde S_j: \tilde {\mathcal{K}} \to \tilde {\mathcal{K}}$ by $(\tilde S_j f)(e^{i\theta})=e^{i \theta_j } S_j f(e^{i\theta})$ for all $f\in \tilde {\mathcal{K}}.$ Then the operator tuple $\tilde{\boldsymbol{S}}=(\tilde{S}_1, \ldots, \tilde{S}_d)$ is commuting and in fact, a spherical unitary. 
     Further, for any $\alpha, \gamma, \eta \in \mathbb Z_+^d,$
     \beqn \inp{ W^* \tilde{\boldsymbol S}^\alpha W e_\gamma}{e_\eta}_{\mathcal{H}}= \inp{\tilde{\boldsymbol S}^\alpha We_\gamma}{We_\eta}_{\tilde{\mathcal K}}
     &=&\int_{\mathbb T^d} e^{i \theta \cdot (\alpha+\gamma-\eta)} \inp{\boldsymbol S^\alpha e_\gamma}{e_\eta}_{\mathcal K} \frac{d\theta}{(2\pi)^d}\\
     &=& \begin{cases}
          \inp{\boldsymbol S^\alpha e_\gamma}{e_\eta}_{\mathcal{K}} & \text{ if } \alpha+\gamma=\eta\\
          0 & \text{ elsewhere}
     \end{cases}\\
     &=& \inp{\boldsymbol T^\alpha e_\gamma}{e_\eta}_{\mathcal{H}}.\eeqn
     The last equality in the above expression follows from the fact that $\boldsymbol T$ is a $d$-variable weighted shift.  Subsequently, $\boldsymbol T$ dilates to the spherical unitary $\tilde{ \boldsymbol S}.$ For every $e^{i\varphi}\in \mathbb T^d$, let $\pi(e^{i\varphi})$ be a linear map defined as $(\pi(e^{i\varphi}) f)(e^{i\theta}):=f(e^{i(\theta-\varphi)})$ for all $f\in \tilde{\mathcal{K}}.$ Then $\pi$ is a unitary representation of $\mathbb T^d$ and it is easy to verify that $\pi(e^{i\varphi}) \tilde{ S}_j = e^{-i\varphi_j} \tilde S_j \pi(e^{i\varphi})$ for all $j=1,\ldots,d$. This proves the first part. 

     For fixed $e^{i\varphi}=(e^{i\varphi_1}, \ldots, e^{i\varphi_d})\in \mathbb T^d$, $\pi(e^{i\varphi})$ is a unitary and $z=(z_1,\ldots, z_d) \mapsto e^{i\varphi} z:=(e^{i\varphi_1}z_1, \ldots, e^{i\varphi_d}z_d)$ is a homeomorphism of $\partial\mathbb B_d$. The maps $F$ and $G$ defined on Borel subsets of $\partial\mathbb B_d$ as $F(\Delta)=\pi(e^{i\varphi})E(\Delta)\pi(e^{i\varphi})^*$ and $G(\Delta)= E(e^{i\varphi} \Delta)$ are spectral measures on $\partial\mathbb B_d.$ Moreover,
     \beqn \int_{\partial\mathbb B_d} z_j dF(z) =
\pi(e^{i\varphi}) \tilde{S}_j \pi(e^{i\varphi})^*
= e^{-i\varphi_j} \tilde{S}_j=\int_{\partial \mathbb B_d} e^{-i\varphi_j} z_j dE(z)=\int_{\partial \mathbb B_d} z_j dG(z).\eeqn
Thus $F$ and $G$ are both spectral measures for the tuple $(e^{-i\varphi_1}\tilde{S}_1, \ldots, e^{-i\varphi_d}\tilde{S}_d).$ The proof of the second part follows from the uniqueness of the spectral measure. 
\end{proof}

We are now ready to prove our main result.

\begin{proof}[Proof of Theorem \ref{iff condition}]
Assume that $\boldsymbol T$ admits a spherical dilation. Then there is a spherical dilation $\tilde{\boldsymbol S}$ on $\tilde{\mathcal{K}}$ with the spectral measure $E$ as obtained in Lemma \ref{lemma invariance}. Moreover, it follows from the proof of Lemma \ref{lemma invariance} that the uniatry representation $\pi$ of $\mathbb T^d$ satisfies 
\beq \label{eq 3}\pi(e^{i\varphi}) We_\alpha= e^{-i\varphi \cdot \alpha} We_\alpha, \; \text{ and }\; \pi(e^{i\varphi})^* We_\alpha= e^{i\varphi \cdot \alpha} We_\alpha, \quad \alpha \in \mathbb Z_+^d,\eeq
 where $W$ is the isometric embedding of $\mathcal{H}$ into $\tilde{\mathcal{K}}.$
We define a family $(\mu_{\alpha, \gamma})_{\alpha, \gamma \in \mathbb Z_+^d}$ of complex regular Borel measures given by $\mu_{\alpha, \gamma}(\Delta):=\inp{E(\Delta)We_\alpha}{We_\gamma}$ for every Borel subset $\Delta \subseteq \partial \mathbb B_d.$ 
For any $e^{i\varphi} \in \mathbb T^d$, \eqref{eq 3} together with
part $(ii)$ of Lemma \ref{lemma invariance} yields
\beqn \mu_{\alpha, \gamma}(e^{i \varphi} \Delta)&=&\inp{E(e^{i \varphi} \Delta) We_\alpha}{We_\gamma}\\
&=&\inp{E(\Delta) \pi(e^{i\varphi})^*  We_\alpha}{\pi(e^{i\varphi})^* We_\gamma}\\
&=&e^{i \varphi \cdot (\alpha-\gamma)} \inp{E(\Delta) We_\alpha}{We_\gamma}\\
    &=&e^{i \varphi \cdot (\alpha-\gamma)} \mu_{\alpha, \gamma}(\Delta).\eeqn
   In particular, $\mu_{\alpha, \alpha}$ is $\mathbb T^d$-invariant measure and $\mu_{\alpha, \alpha}(\partial\mathbb B_d)=\|We_\alpha\|^2=1.$ Hence, $\mu_{\alpha, \alpha}$ is a Reinhardt measure. This proves $(R).$
     Now, for any $\alpha, \gamma \in \mathbb Z_+^d$, 
    \beqn \frac{\beta_{\alpha+\gamma}}{\beta_\gamma} = \inp{\boldsymbol T^\alpha e_\gamma}{e_{\alpha+\gamma}}_{\mathcal{H}}=\inp{\tilde{\boldsymbol S}^\alpha We_\gamma}{We_{\gamma+\alpha}}_{\tilde{\mathcal K}}&=&\int_{\partial\mathbb B_d} z^\alpha d\inp{ E(z) We_\gamma}{We_{\gamma+\alpha}}_{\tilde{\mathcal K}}\\
    &=&\int_{\partial\mathbb B_d} z^\alpha d\mu_{\gamma, \gamma+\alpha}.\eeqn
    This establishes $(M)$. Let $(h_\alpha)_{\alpha \in \mathbb Z_+^d}$ be a finitely supported family of complex numbers, and let $\Delta$ be a Borel subset of $\partial\mathbb B_d.$ Since $E(\Delta)$ is positive,
    \beqn \sum_{\alpha, \gamma} h_\alpha \overline{h_\gamma} \mu_{\alpha, \gamma}(\Delta) = \sum_{\alpha, \gamma} h_\alpha \bar{h}_\gamma \inp{E(\Delta) We_\alpha}{We_\gamma}=\inp{E(\Delta)(\sum_\alpha h_\alpha We_\alpha)}{\sum_\alpha h_\alpha We_\alpha)} \geq 0.\eeqn
    Thus $(P)$ holds.

    Conversely, assume that there is a family $(\mu_{\alpha, \gamma})_{\alpha, \gamma \in \mathbb Z_=^d}$ of complex regular Borel measure with properties $(R), (M)$ and $(P)$. 
    Let $V$ be the vector space of finitely supported families $f=(f_\alpha)_{\alpha\in \mathbb Z_+^d}$ in $C(\partial\mathbb B_d).$ Define a sesquilinear form on $V$ as follows
    $$\inp{f}{g}_0=\sum_{\alpha, \gamma} \int_{\partial\mathbb B_d} f_\alpha \bar{g}_\gamma d\mu_{\alpha, \gamma}, \qquad f=(f_\alpha)_{\alpha\in \mathbb Z_+^d}, \; g=(g_\alpha)_{\alpha\in \in \mathbb Z_+^d} \in V.$$ 
  For any finitely supported family of simple functions $s=(s_\alpha)_{\alpha\in \mathbb Z_+^d}$ on $\partial\mathbb B_d,$ there is a disjoint partition $\{\Delta_k\}^{n_s}_{k=1}$ of $\partial\mathbb B_d$ into Borel subsets such that 
    $$s_\alpha=\sum_{k=1}^{n_s} c_{\alpha, k} \chi _{\Delta_k}, \qquad c_{\alpha, k}\in \mathbb C.$$ By using $(P)$, we have $\inp{s}{s}_0 \geq 0.$ Since continuous functions on $\partial\mathbb B_d$ can be approximated pointwise by simple functions on $\partial\mathbb B_d$, it follows that $\inp{f}{f}_0 \geq 0$ for all $f\in V.$
    Let $\mathcal{N}=\{f \in V: \inp{f}{f}_0=0\}$. Consider the quotient space $V/ \mathcal{N}$ with the inner product $\inp{\cdot}{\cdot}$ induced by $\inp{\cdot}{\cdot}_0.$
    Let $\mathcal{K}$ be the completion of $(V/ \mathcal{N},\inp{\cdot}{\cdot}).$

    For $h\in C(\partial\mathbb B_d)$ define $\pi(h): \mathcal{K} \to \mathcal{K}$ as $\pi(h)(f)=(h f_\alpha)_{\alpha\in \mathbb Z_+^d}$, $f=(f_\alpha)_{\alpha \in \mathbb Z_+^d} \in \mathcal{K}.$ It is easy to verify that $\pi(h_1 h_2)=\pi(h_1)\pi(h_2)$ and $\pi(\bar{h})=\pi(h)^*$, $h_1, h_2,, h\in \mathcal{K}.$  
    Thus $\pi $ is a unital $*$-homomorphism of the commutative $C^*$-algebra $C(\partial\mathbb B_d).$ Let $S_j:=\pi(z_j)$ for $j=1,\ldots, d$, then $\boldsymbol S=(S_1,\ldots, S_d)$ is a spherical unitary.

    We now show that the $d$-variable weighted shift $\boldsymbol T$ dilates to $\boldsymbol S.$ For any $\alpha\in \mathbb Z_+^d$, consider the family $\delta_\alpha =(f_\gamma)_{\gamma\in \mathbb Z_+^d}$ with $f_\gamma$ is the constant function $1$ when $\gamma=\alpha$ and, zero elsewhere.
    Define $W: \mathcal{H} \to \mathcal{K}$ given by $W e_\alpha =\delta_\alpha$ for all $\alpha \in \mathbb Z_+^d$. Since $\mu_{\alpha}=\mu_{\alpha, \alpha}$ is a Reinhardt measure, we have $\|We_\alpha\|^2=\|\delta_\alpha\|^2=\int_{\partial\mathbb B_d} d\mu_{\alpha}=1$ for all $\alpha\in \mathbb Z_+^d.$ Moreover,  since $\{\delta_\alpha: \alpha \in \mathbb Z_+^d\}$ is an orthonormal subset in $\mathcal K$, $W$ is an isometric embedding of $\mathcal{H}$ into $\mathcal{K}$.
    By using $(R)$ together with $\mathbb T^d$-invariance of $\partial\mathbb B_d$ we get
    $$\int_{\partial\mathbb B_d} e^{i\varphi\cdot(\gamma-\eta)} z^\alpha d\mu_{\gamma, \eta}(z)= \int_{\partial\mathbb B_d} z^\alpha d\mu_{\gamma, \eta}(e^{i\varphi}z)=\int_{\partial\mathbb B_d} e^{-i\varphi \cdot\alpha} z^\alpha d\mu_{\gamma, \eta}(z), \; \alpha, \gamma, \eta \in \mathbb Z_+^d.$$ Consequently, $\int_{\partial \mathbb B_d} z^\alpha d\mu_{\gamma, \eta}=0$ unless $\eta=\gamma+\alpha.$
    Therefore, 
    \beqn \inp{\boldsymbol S^\alpha We_\gamma}{W e_\eta}_{\mathcal{K}}&=& \inp{\pi(z^\alpha) \delta_\gamma}{\delta_\eta}_{\mathcal K}=\int_{\partial\mathbb B_d} z^\alpha d\mu_{\gamma, \eta}(z)\\
    &=& \begin{cases}
        \frac{\beta_{\gamma+\alpha}}{\beta_\gamma}, & \text{ if } \eta=\gamma+\alpha\\
        0, & \text{elsewhere}
    \end{cases}\\
    &=& \inp{\boldsymbol T^\alpha e_\gamma}{e_\eta}_{\mathcal H}.\eeqn
    In the second equality of the above calculation, we have used $(M)$. Consequently, the $d$-variable weighted shift $\boldsymbol T$ dilates to the spherical unitary $\boldsymbol S.$ This completes the proof.
\end{proof}

Let $\boldsymbol T$ and $\hat {\boldsymbol T}$ be two $d$-variable weighted shifts with the weight sequences $\{w_\alpha^{(j)}\}$ and $\{{\hat w_\alpha^{(j)}}\}$, respectively.
We say that $\boldsymbol T$ is dominated by $\hat{\boldsymbol T}$ if
$|w_\alpha^{(j)}|\leq|\hat w_\alpha^{(j)}|$
for all $\alpha\in\mathbb Z_+^d$ and $1\leq j\leq d$. The following result shows that a $d$-weighted shift admits a spherical dilation if and only if it is dominated by a $d$-variable weighted shift that admits a spherical dilation. Since the `only if' part is trivial, we provide a proof for the `if' part.

\begin{corollary} \label{domination by dilation}
    Let $\boldsymbol U$ be a $d$-variable weighted shift with weight sequence $\{u_\alpha^{(j)}\}$ that admits a spherical dilation. Then every $d$-variable weighted shift $\boldsymbol T$ dominated by $\boldsymbol U$ also admits a spherical dilation.
\end{corollary}

\begin{proof}
Let $\boldsymbol T$ be a $d$-variable weighted shift with weight sequence $\{w_\alpha^{(j)}\}$, dominated by $\boldsymbol U$, that is, $|w_\alpha^{(j)}| \leq |u_\alpha^{(j)}| $ for all $\alpha \in \mathbb Z_+^d$ and $1\leq j \leq d.$
Since $\boldsymbol U$ admits a spherical dilation, Theorem \ref{iff condition} yields a family $(\nu_{\alpha,\gamma})_{\alpha,\gamma\in\mathbb Z_+^d}$ of complex regular Borel measures supported on $\partial\mathbb B_d$ satisfying conditions $(R)$, $(M)$, and $(P)$. Let $\{\beta_\alpha\}_{\alpha \in \mathbb Z_+^d}$ and $\{\beta^u_{\alpha}\}_{\alpha \in \mathbb Z_+^d}$ be the moments associated with the $d$-variable weighted shifts $\boldsymbol T$ and $\boldsymbol U$, respectively. For any $\alpha\in \mathbb Z_+^d$, let $q_\alpha=\frac{\beta_\alpha}{\beta_\alpha^u}$, then 
$$\frac{q_{\alpha+\epsilon_j}}{q_\alpha}= \frac{\beta_{\alpha+\epsilon_j}}{\beta_{\alpha+\epsilon_j}^u} \frac{\beta_\alpha^u}{\beta_\alpha}=\frac{|w_\alpha^{(j)}|}{|u_\alpha^{(j)}|}\leq 1, \qquad \alpha \in \mathbb Z_+^d,\; 1\leq j \leq d.$$
In particular, $q_{\alpha+\gamma}\leq q_{\alpha} \leq q_0=1$ for all $\alpha, \gamma \in \mathbb Z_+^d.$ We define a family $(\mu_{\alpha, \gamma})_{\alpha, \gamma\in \mathbb Z_+^d}$ of complex regular Borel measures supported on $\partial\mathbb B_d$ as follows: 
$$\mu_{\alpha, \gamma}=C_{\alpha, \gamma} \nu_{\alpha, \gamma}, \;\; \text{ where }\;\; C_{\alpha, \gamma}=\frac{\min \{q_\alpha^2, q_\gamma^2\}}{q_\alpha q_\gamma}, \; \; \alpha, \gamma \in \mathbb Z_+^d.$$ For any $e^{i\varphi}\in \mathbb T^d$ and Borel subset $\Delta \subseteq \partial\mathbb B_d$, 
$$\mu_{\alpha, \gamma}(e^{i\varphi}\Delta)= C_{\alpha,\gamma} \nu_{\alpha, \gamma}(e^{i\varphi} \Delta)= C_{\alpha,\gamma} e^{i\varphi\cdot(\alpha-\gamma)}  \nu_{\alpha, \gamma}( \Delta)= e^{i\varphi\cdot(\alpha-\gamma)} \mu_{\alpha, \gamma}(\Delta), \qquad \alpha, \gamma \in \mathbb Z_+^d.$$
Moreover, $\mu_{\alpha, \alpha}(\Delta)=C_{\alpha, \alpha}\nu_{\alpha, \alpha}(\partial\mathbb B_d)=1$. Hence, the family $(\mu_{\alpha, \gamma})_{\alpha, \gamma \in \mathbb Z_+^d}$ satisfy  $(R).$ For any $\alpha, \gamma \in \mathbb Z_+^d$, as $\min\{q_{\alpha}, q_{\alpha+\gamma}\}=q_{\alpha+\gamma}$, we get 
$$\int_{\partial\mathbb B_d} z^\alpha d\mu_{\gamma, \gamma+\alpha}(z)=\frac{q_{\gamma+\alpha}^2}{q_\gamma q_{\gamma+ \alpha}} \int_{\partial} z^\alpha d\nu_{\gamma, \gamma+\alpha}(z)=\frac{q_{\gamma+\alpha}}{q_{\gamma}}\frac{\beta^u_{\gamma+\alpha}}{\beta^u_{\gamma}}=\frac{\beta_{\gamma+\alpha}}{\beta_{\gamma}}.$$
Note that $C_{\alpha, \gamma}=\frac{\min\{q_\alpha^2, q_{\gamma}^2\}}{q_\alpha q_\gamma}=\frac{1}{q_\alpha q_\gamma}\int_0^1 \chi_{[0, q_\alpha^2]}(t) \chi_{[0, q_\gamma^2]}(t)dt$ for all $\alpha, \gamma \in \mathbb Z_+^d.$ Consequently, for any finitely supported family $(h_\alpha)_{\alpha\in \mathbb Z_+^d}$ of complex numbers and Borel subset $\Delta\subseteq \partial\mathbb B_d$, 
\beqn \sum_{\alpha, \gamma}h_\alpha \overline{h_\gamma} \mu_{\alpha, \gamma}(\Delta)&=&  \sum_{\alpha, \gamma}h_\alpha \overline{h_\gamma}\frac{1}{q_\alpha q_\gamma}\int_0^1 \chi_{[0, q_\alpha^2]}(t) \chi_{[0, q_\gamma^2]}(t)  \nu_{\alpha, \gamma}(\Delta)dt\\
&=& \int_{0}^1 \left(\sum_{\alpha, \gamma} \frac{h_\alpha}{q_\alpha} \chi_{[0, q_\alpha^2]}(t)\overline{\left(\frac{h_\gamma}{q_\gamma} \chi_{[0, q_\gamma ^2]}(t)\right)} \nu_{\alpha, \gamma}(\Delta)\right)dt \geq 0.\eeqn
Since the family $(\mu_{\alpha, \gamma})_{\alpha, \gamma\in \mathbb Z_+^d}$ of complex regular Borel measures supported on $\partial\mathbb B_d$ satisfies conditions $(R), (M),$ and $(P)$, the result now follows from Theorem \ref{iff condition}. 
\end{proof}

A $d$-variable weighted shift $\boldsymbol S^u$ with weight sequence $\{u_\alpha^{(j)}\}$ is said be {\it spherical isometric} if  $\sum_{j=1}^d |u_\alpha^{(j)}|^2 =1$ for all $\alpha \in \mathbb Z_+^d$ and $1\leq j \leq d.$ It follows from \cite[Proposition 2]{At1990} that $\boldsymbol S^u$ is subnormal and its minimal normal extension is a spherical unitary. In particular, the $d$-variable weighted shift $\boldsymbol S^u$ admits a spherical dilation.
The next result follows immediately from Corollary \ref{domination by dilation}.
\begin{corollary} \label{domination by isometry}
    Let $\boldsymbol U$ be a spherical isometric $d$-variable weighted shift with weight sequence $\{u_\alpha^{(j)}\}$. Then every $d$-variable weighted shift  $\boldsymbol T$ with weight sequence $\{w_\alpha^{(j)}\}$ satisfying $|w_{\alpha}^{(j)}| \leq |u_\alpha^{(j)}|$ for all $\alpha \in \mathbb Z_+^d$ and $1\leq j\leq d$ admits a spherical  dilation.
\end{corollary}
\begin{remark}
Here are a few quick remarks.
\begin{itemize}
    \item [(i)] Consider a spherical isometric $d$-variable weighted shift $\boldsymbol S^u$ on $\mathcal H$ with weight sequence $u=\{u_\alpha^{(j)}\}.$ 
    Let $\boldsymbol N^u=(N_1^u, \ldots N_d^u)$ be the minimal normal extension of $\boldsymbol S^u$ defined on $\mathcal{K}$ containing $\mathcal{H}.$ If a $d$-variable weighted shift $\boldsymbol T$ with weight sequence $\{w_\alpha^{(j)}\}$ dilates to the spherical unitary $\boldsymbol N^u$, then $\{w_\alpha^{(j)}\}$ satisfies
    $$|w_\alpha ^{(j)}| =\|T_j e_\alpha\|=\|P_{\mathcal{H}} N_j^{(u)} |_{\mathcal{H}} e_\alpha\| \leq \|N_j^{(u)} e_\alpha\| =\| S_j^{(u)} e_\alpha\|=|u_\alpha ^{(j)}|, \; \alpha \in \mathbb Z_+^d, \; 1\leq j\leq d.$$ 
 \item[(ii)] Note that the weight sequence $\{w_\alpha^{(j)}\}$ considered in \cite[Theorem 5]{DGK2026} satisfy $|w_\alpha^{(j)}| \leq m_j, \; \alpha \in \mathbb Z_+^d, \; 1\leq j \leq d$ for some positive real numbers $m_1,\ldots, m_d$ with $\sum_{j=1}^d m_j^2 \leq 1.$ Without loss of generality, the constants $m_j$ can be enlarged, if necessary, so that $\sum_{j=1}^d m_j^2= 1.$
Thus, \cite[Theorem 5]{DGK2026} follows from Corollary \ref{domination by isometry} by taking $u_\alpha^{(j)}=m_j$ for all $\alpha \in \mathbb Z_+^d, \; 1\leq j\leq d$.
\item[(iii)] Let $\boldsymbol T$ be a $d$-variable weighted shift with the weight sequence $\{w_\alpha^{(j)}\}$ which is spherically balanced, that is, there is a sequence $\{\gamma_k\}_{k \in \mathbb Z_+}$ and a Reinhardt measure $\mu$ supported on $\partial\mathbb B_d$ such that $\beta_\alpha=\gamma_{|\alpha|}\|z^\alpha\|_{L^2(\partial\mathbb B_d, \mu)}$ for all $\alpha \in \mathbb Z_+^d$ (see \cite[Definition 1.5]{CK2014}). In addition, if $\boldsymbol T$ is a spherical contraction then $\frac{\gamma_{|\alpha|+1}}{\gamma_{|\alpha|}}\leq 1$ (\cite[p.  512]{Sk2016}). Let $\boldsymbol S^u$ be a $d$-variable weighted shift with weight sequence $\{u_\alpha^{(j)}\}$ given by $$u_\alpha^{(j)}=\frac{\|z^{\alpha+\epsilon_j}\|_{L^2(\partial\mathbb B_d, \mu)}}{\|z^{\alpha}\|_{L^2(\partial\mathbb B_d, \mu)}}, \qquad \alpha \in \mathbb Z_+^d, \;1\leq j\leq d.$$ Then $\boldsymbol S^u$ is a spherical isometry and $\boldsymbol T$ is dominated by $\boldsymbol S^u.$
Therefore, \cite[Theorem 7]{DGK2026} also follows from Corollary \ref{domination by isometry}.
\end{itemize}
\end{remark}

However, the sufficient condition given in Corollary \ref{domination by isometry} is not necessary for a $d$-variable weighted shift to admit a spherical dilation. We conclude this section with an example of a $d$-variable weighted shift that admits a spherical dilation but is not dominated by any spherical isometric $d$-variable weighted shift.

\begin{example}
Fix $p\in(0,1)\setminus\{\tfrac12\}$ and $0<\varepsilon<1$, and set
$$r_1=(1-\varepsilon)p+\frac{\varepsilon}{2}, \qquad r_2=(1-\varepsilon)(1-p)+\frac{\varepsilon}{2}.$$
For $\alpha=(\alpha_1,\alpha_2)\in\mathbb Z_+^2$, we define
$$ \beta_\alpha= \begin{cases}
1,&\alpha=(0,0),\\[1mm]
\sqrt{r_i},&\alpha=\epsilon_i, \\[1mm]
\sqrt{\varepsilon}\,2^{-|\alpha|/2},&|\alpha|\geq2,
\end{cases} \text{ and }\;\; w_\alpha^{(j)}=\frac{\beta_{\alpha+\epsilon_j}}{\beta_\alpha}= 
\begin{cases}
        \sqrt{r_j}, &  \alpha=0,\\
        \sqrt{\frac{\epsilon}{4 r_i}}, & \alpha=\epsilon_i,\\
        \frac{1}{\sqrt{2}}, & |\alpha| \geq 2.
    \end{cases}$$
Let $\boldsymbol T$ be a $2$-variable weighted shift, with the weight sequence $\{w_\alpha^{(j)}\}$, with respect to the standard orthonormal basis $\{e_\alpha: \alpha\in \mathbb Z_+^2\}$ of $\ell^2(\mathbb Z_+^2).$  
 We show that $(i)$ $\boldsymbol T$ admits a spherical dilation, $(ii)$ $\boldsymbol T$ can not be dominated by any spherical isometric $2$-variable weighted shift. 

Let $dm$ be the normalized Haar measure on $\mathbb T^2$, and $\mathcal K=L^2(\mathbb T^2,dm)\oplus L^2(\mathbb T^2,dm).$ Define two linear operators $S_1$ and $S_2$ on  $\mathcal K$ as follows:
$$ S_1(f,g)=\left(\sqrt p\,z_1f,\;\frac{z_1}{\sqrt2}g\right), \qquad S_2(f,g)=\left(\sqrt{1-p}\,z_2f,\;\frac{z_2}{\sqrt2}g\right). $$
Then $\boldsymbol S=(S_1,S_2)$ is a commuting tuple of normal operators satisfying $S_1^*S_1+S_2^*S_2=I_{\mathcal K}$, that is, $\boldsymbol S$ is a spherical unitary. 

For any $\alpha=(\alpha_1, \alpha_2) \in \mathbb Z_+^2,$ set $P_\alpha=p^{\alpha_1}(1-p)^{\alpha_2}$ and let $\chi_\alpha=1$ if $|\alpha|\leq 1$ and $0$ otherwise.
Since $\beta_\alpha^2=(1-\varepsilon)\chi_\alpha P_\alpha +\varepsilon\,2^{-|\alpha|} $ for $\alpha \in \mathbb Z_+^2$, the operator $V: \ell^2(\mathbb Z_+^2) \to \mathcal{K}$ given by
$$ (Ve_\alpha)(z) =\frac{z^\alpha}{\beta_\alpha} \left(\sqrt{1-\varepsilon}\,\chi_\alpha\sqrt{P_\alpha}, \;\;   \sqrt{\varepsilon}\,2^{-|\alpha|/2}\right), \qquad \alpha \in \mathbb Z_+^2$$
embeds $\ell^2(\mathbb Z_+^2)$ isometrically into $\mathcal{K}.$ 
Since $\chi_{\alpha+\gamma}\chi_\alpha=\chi_{\alpha+\gamma}$, the orthogonality of monomials in $L^2(\mathbb T^2, dm)$ yields
$$  \langle Ve_\eta,\boldsymbol S^\gamma Ve_\alpha\rangle =\delta_{\eta,\alpha+\gamma}\, \frac{(1-\varepsilon)\chi_{\alpha+\gamma}P_{\alpha+\gamma} +\varepsilon\,2^{-|\alpha+\gamma|}} {\beta_{\alpha+\gamma}\beta_\alpha} =\delta_{\eta,\alpha+\gamma}\, \frac{\beta_{\alpha+\gamma}}{\beta_\alpha}, \qquad \alpha,\eta,\gamma\in\mathbb Z_+^2,$$
where $\delta_{\alpha, \gamma}$ is the Kronecker delta.
On the other hand, we have
$$\boldsymbol T^\gamma e_\alpha =\frac{\beta_{\alpha+\gamma}}{\beta_\alpha}e_{\alpha+\gamma}.$$
Thus, $V^*\boldsymbol S^\gamma V=\boldsymbol T^\gamma$ for every $\gamma\in\mathbb Z_+^2.$ This proves $(i),$ that is, $\boldsymbol T$ admits a spherical dilation.

We now assume that for each $\alpha\in \mathbb Z_+^2$ and $j=1,2, \, w_\alpha^{(j)} \leq |u_\alpha^{(j)}|$ for some spherical isometric $2$-variable weighted shift $\boldsymbol S^u$ with weight sequence $\{u_\alpha^{(j)}\}.$ Therefore, for $|\alpha|\geq2$,
$$ 1=\frac{1}{2}+\frac{1}{2}\leq |u_\alpha^{(1)}|^2+|u_\alpha^{(2)}|^2  =1,$$
and hence $|u_\alpha^{(1)}|=|u_\alpha^{(2)}|=1/\sqrt2$. 
For $\alpha=\epsilon_1, \epsilon_2 $, it follows from the commutativity of the tuple $\boldsymbol S^u$ that $|u_\alpha^{(1)}|=|u_\alpha^{(2)}|.$ Furthermore, spherical isometric condition forces $|u_\alpha^{(1)}|=|u_\alpha^{(2)}|=1/\sqrt2$. Similarly, we get $|u_0^{(1)}|=|u_0^{(2)}|=1/\sqrt2$. Hence, $w_\alpha^{(j)} \leq \frac{1}{\sqrt{2}}$ for all $\alpha\in \mathbb Z_+^2$ and $j=1,2.$ However, since $r_1+r_2=1$ and $r_1\neq r_2$, either $w_0^{(1)}= \sqrt{r_1} > \frac{1}{\sqrt{2}}$ or $w_0^{(2)}=\sqrt{r_2} > \frac{1}{\sqrt{2}}.$ This proves $(ii)$, that is, the $2$-variable weighted shift $\boldsymbol T$ with weight sequence $\{w_\alpha^{(j)}\}$ can not be dominated by any spherical isometric $2$-variable weighted shift.
\end{example}

\bibliographystyle{amsplain}
	
\end{document}